\documentclass[pdflatex,sn-mathphys-num]{sn-jnl}

\usepackage{siunitx}
\usepackage{mhchem}
\usepackage{moreverb}
\usepackage{multirow}
\usepackage{bm}
\usepackage{booktabs}

\everymath{\displaystyle}
\renewcommand{\orcid}[1]{\textnormal{(ORCID: #1)}}

\begin{document}

\title{Competing mechanisms in monopolar cardiac PFA modelling can reproduce experimentally observed asymmetric lesions}
\author[1]{\fnm{Argyrios} \sur{Petras} \orcid{0000-0002-3278-620X}}
\author[1]{\fnm{Luca} \sur{Pasini} \orcid{0009-0003-1805-7347}}
\author[2]{\fnm{Gerard} \sur{Amorós-Figueras} \orcid{0000-0002-2109-5550}}
\author[2]{\fnm{Zoraida} \sur{Moreno Weidmann} \orcid{0000-0003-1071-4077}}
\author[3]{\fnm{Aurel} \sur{Neic}\orcid{0000-0002-5192-1307}}
\author[4]{\fnm{Tomás} \sur{García-Sánchez}\orcid{0000-0002-1115-0683}}
\author[2]{\fnm{David} \sur{Viladés Medel}\orcid{0000-0002-3638-9703}}
\author[5,6]{\fnm{Edward J.} \sur{Vigmond}\orcid{0000-0003-1388-3589}}
\author[4]{\fnm{Antoni} \sur{Ivorra}\orcid{0000-0001-7718-8767}}
\author[2]{\fnm{Jose M.} \sur{Guerra}\orcid{0000-0001-5397-9177}}
\author*[1,7]{\fnm{Luca} \sur{Gerardo-Giorda}\orcid{0000-0001-8467-1247}\email{luca.gerardo-giorda@jku.at}}

\affil[1]{
  \orgdiv{Johann Radon Institute for Computational and Applied Mathematics (RICAM)},
  \orgname{Austrian Academy of Sciences},
  \street{Altenbergerstrasse 69}, \city{Linz}, \postcode{4040}, \country{Austria}}

\affil[2]{
  \orgdiv{Hospital de la Santa Creu i Sant Pau, IR SANT PAU},
  \orgname{Universitat Autònoma de Barcelona, CIBERCV},
  \street{Carrer de Sant Quintí 77}, \city{Barcelona}, \postcode{08041}, \country{Spain}}

\affil[3]{
  \orgname{NumeriCor GmbH},
  \street{Conrad-von-Hötzendorf-Straße 26}, \city{Graz}, \postcode{8010}, \country{Austria}}

\affil[4]{
  \orgdiv{Department of Engineering},
  \orgname{Universitat Pompeu Fabra},
  \street{Tánger 122-140}, \city{Barcelona}, \postcode{08018}, \country{Spain}}

\affil[5]{
  \orgname{Liryc Heart Rhythm Disease Institute, Fondation Bordeaux University},
  \street{Av. du Haut Lévêque}, \city{Pessac}, \postcode{33600}, \country{France}}

\affil[6]{
  \orgname{CNRS, Bordeaux INP, IMB, University of Bordeaux},
  \street{A33}, \city{Talence}, \postcode{33400}, \country{France}}

\affil[7]{
  \orgdiv{Institute for Mathematical Methods in Medicine and Data Based Modeling},
  \orgname{Johannes Kepler University},
  \street{Altenbergerstrasse 69}, \city{Linz}, \postcode{4040}, \country{Austria}}

\date{}

\abstract{

\textbf{Purpose}
Pulsed field ablation (PFA) is an emerging technique for cardiac arrhythmia treatment that combines procedural efficiency with reduced collateral damage. However, existing computational models fail to reproduce the asymmetric lesion morphologies observed in monopolar focal ablation. This study aims to develop a mathematical framework capable of capturing these asymmetric shapes.

\textbf{Methods}
We propose a phenomenological computational model incorporating two competing mechanisms affecting tissue conductivity: (1) electroporation dependent on cardiomyocyte orientation and (2) voltage-induced gap-junction closure. The model is analyzed through variance-based polynomial chaos expansion to assess parameter sensitivity and is calibrated using an open-chest porcine ventricular geometry.

\textbf{Results}
The model reproduces experimentally observed lesion width-to-depth ratios and demonstrates that electroporation threshold is the dominant parameter influencing lesion size. Lesion morphology along the fibers is primarily governed by the interplay between electroporation-induced conductivity increase and gap-junction-mediated conductivity reduction, while transverse conductivity changes mainly determine lesion depth and volume. {When gap-junction closure is removed, the asymmetry along the fibers is lost and is not fully recovered by increasing the transverse conductivity up to six times its baseline value.}

\textbf{Conclusions}
The proposed framework is capable of capturing asymmetric lesion formation in cardiac PFA and provides mechanistic insight into the role of subcellular processes, establishing a foundation for protocol-specific and anisotropy-aware modelling of lesion formation.
}


\maketitle

\bmhead{Acknowledgements}
A.P and L.GG acknowledge the partial support of the State of Upper Austria. A.P acknowledges the FFG Bridge grant PFA-Mod. G.AF, Z.MW, T.GS, D.VM, A.I and J.G acknowledge partial support by Fundaci\'o La Marat\'o de TV3 (grant no. 202320-30-31). A.I gratefully acknowledges financial support by ICREA under the ICREA Academia program. 

\pagebreak

\section{Introduction}
Pulsed field ablation (PFA) has recently emerged as a promising non-thermal alternative for the treatment of cardiac arrhythmias. In contrast to conventional thermal ablation techniques such as radiofrequency (RF) or cryoablation, PFA relies on the application of short, high-voltage electric pulses that create transient pores in the cell membrane, leading to a loss of homeostasis and ultimately to the irreversible electroporation (IRE) of the target cells~\cite{Chun2024}. The method offers several clinical advantages: it is highly tissue-selective, spares critical structures such as the esophagus and phrenic nerve, and allows rapid lesion formation with simplified procedural workflows~\cite{Gunawardene2025}, while moderately increasing the tissue surface temperature \cite{VzquezCalvo2025}. These features have accelerated its adoption for atrial fibrillation ablation and motivated intensive research toward understanding its underlying mechanisms.

Despite its rapid translation into clinical use, the precise biophysical mechanisms governing cardiac PFA lesion formation remain an open research topic. Lesion geometry and transmurality are known to depend on a complex interplay among pulse waveform, electrode configuration, and tissue microstructure. Experimental studies have reported lesion width-to-depth ratios ranging between 0.6 and 1.9 in monopolar focal ablation catheter configurations~\cite{Nakagawa2024,Verma2022,AmorsFigueras2023}. 
The mechanisms responsible remain incompletely understood. One plausible explanation is myocardial anisotropy and orientation-dependent irreversible electroporation damage, as shown in a theoretical study \cite{Castellvi2025}.
However, conventional computational models based on isotropic conductivity formulations consistently predict more symmetric, near-circular lesions, failing to reproduce the asymmetric morphologies observed in-vivo~\cite{petras2025single}. 

Recent modeling efforts have incorporated tissue anisotropy by embedding fiber-dependent conductivity tensors and accounting for heterogeneous tissue composition~\cite{Castellvi2025,Miklavi2024}. In particular, the approach proposed in~\cite{Castellvi2025} has improved the agreement with open-chest experimental data~\cite{AmorsFigueras2023}, while the authors in \cite{Miklavi2024} show accurate lesion volume predictions. However, these models neglect important subcellular processes, such as voltage-gated gap-junction closure, despite their known relevance for cardiac electrophysiology.

Gap junctions, composed primarily of connexin-43 (Cx43) proteins in ventricular cardiomyocytes, provide low-resistance pathways for intercellular electrical coupling along myocardial fibers \cite{Vermij2017}. Under strong electric fields, transmembrane voltages can exceed \qty{200}{mV}, triggering rapid voltage-dependent closure of these channels within milliseconds~\cite{Bukauskas2004,Maciunas2023}. This phenomenon transiently increases longitudinal resistivity, potentially reducing conductivity along the fiber direction during PFA pulse application. In parallel, electroporation-induced pore formation enhances ionic transport across the cell membrane, effectively increasing the conductivity. These two mechanisms act in competition regarding their impact on current distribution: while gap-junction closure restricts current flow along the fiber orientation, membrane permeabilization enhances current spread, jointly shaping the overall anisotropy of the tissue conductivity tensor.
The combined impact of these mechanisms has not yet been quantitatively explored in the context of cardiac PFA. Bridging microscopic electroporation and macroscopic tissue response is essential to explain the range of asymmetric lesion shapes observed experimentally. 

In this work, we introduce a mathematical framework for cardiac PFA that explicitly incorporates two competing mechanisms affecting tissue conductivity: (1) electroporation dependent on cardiomyocyte orientation and (2) voltage-induced gap-junction closure. The presented model is a phenomenological one: the conductivity laws are prescribed at the macroscopic tissue scale and calibrated against lesion morphology, rather than derived from a cell-scale or homogenized formulation. We employ a variance-based global sensitivity analysis to quantify the relative influence of key parameters on lesion morphology, followed by model calibration using an open-chest porcine ventricular geometry. The proposed formulation reproduces experimentally observed width-to-depth ratios and offers a mechanistic interpretation of how the competing conductivity mechanisms shape macroscopic lesion morphology.

\section{Methods}

\subsection{Geometry generation}\label{sec:geometry}

\subsubsection{Tissue slab geometry}\label{sec:geometry_slab}
For the parameter sensitivity analysis, we consider an idealized cylindrical tissue slab of thickness \qty{2}{cm} and radius \qty{4}{cm}, representing a localized region of ventricular myocardium. Myocardial fibers are prescribed analytically following the setup in~\cite{Molinari2022}: they align with the $x$-axis at the epicardial surface and rotate transmurally by \ang{120} across the wall thickness, reproducing the characteristic fiber rotation of ventricular tissue. The footprint of an \qty{8}{Fr} cylindrical catheter is imposed at the center of the epicardial surface to model the electrode--tissue contact. An adaptive tetrahedral mesh is used, with finer elements concentrated near the catheter tip and within a hemispherical region of radius \qty{8}{mm} centered at the tip, progressively coarsening towards the outer boundaries. The mesh refinement level adopted for the sensitivity analysis is selected based on the convergence study reported in Section~\ref{sec:mesh_convergence}.

\subsubsection{Open-chest porcine geometry}
\begin{figure}[h]
    \centering
    \includegraphics[width=\linewidth]{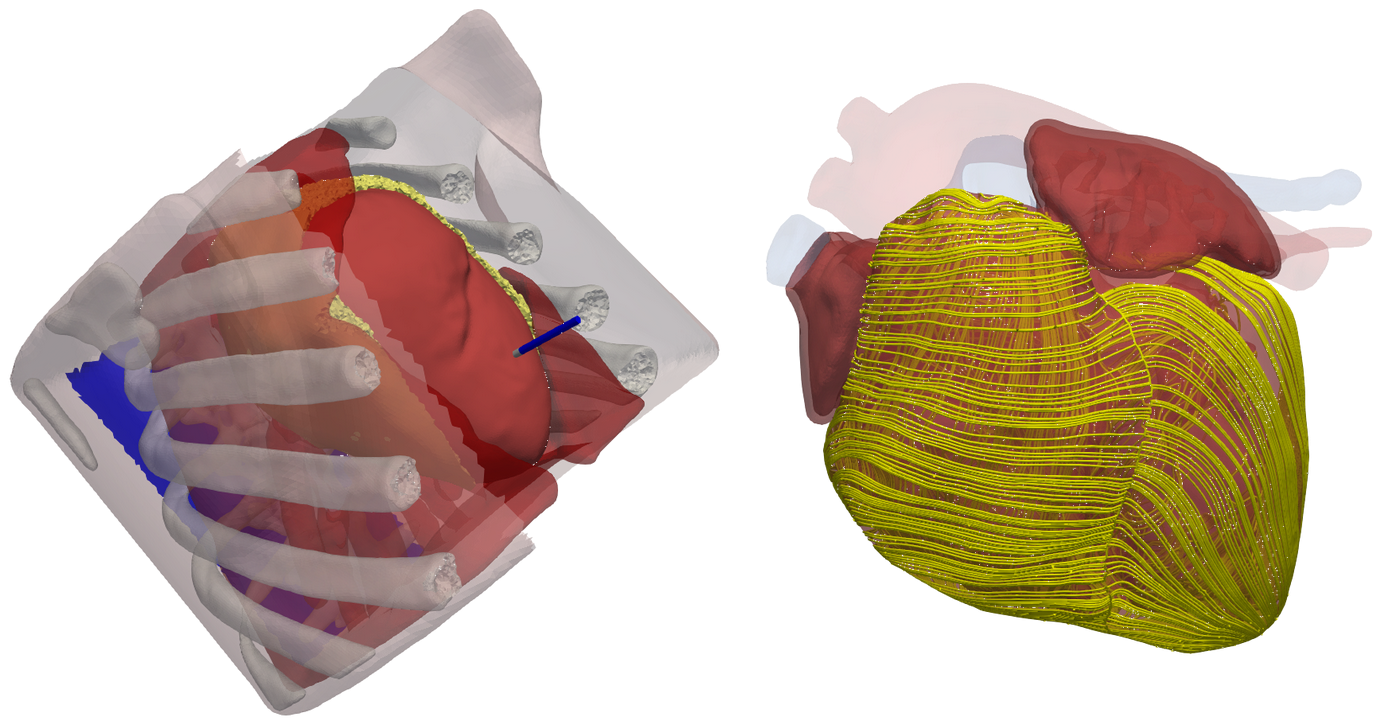}
    \caption{Open-chest porcine geometry (CT scan of a 56\,kg pig) with the catheter placed on the left ventricular epicardium (left) and the rule-based myocardial fibers generated on the ventricles (right).}
    \label{fig:geometry}
\end{figure}

The model geometry as detailed in the supplementary material of \cite{petras2025single} is considered, which is created based on the CT scan of a \qty{56}{\kg} pig. In particular, a catheter positioned on the left ventricle is used, to ensure that no transmural lesions are obtained. Cardiac fibers are generated only on the ventricles using the rule-based method described in \cite{doste2019rule} and the Studio software by NumeriCor GmbH (\url{https://www.numericor.at}), with fiber orientation varying transmurally for the left and right ventricles as well as their outflow tracts. The full discretized geometry consists of approximately \qty{15}{M} tetrahedral elements with local refinement near the electrode-tissue interface. The geometry and cardiac fibers are shown in Fig.~\ref{fig:geometry}.

\subsection{Mathematical model}\label{sec:model}
The electric field is identified by solving a Laplace equation with field-dependent conductivity, given by
\begin{equation}\label{eq:potential}
    \nabla\cdot(\bm\Sigma(\mathbf E)\nabla\Phi) = 0,
\end{equation}
where $\bm\Sigma(\cdot)$ is the electrical conductivity tensor that depends on the electric field intensity $\mathbf E=-\nabla\Phi$, while $\Phi$ is the electrical potential. We consider a transversely isotropic electrical conductivity tensor
\begin{equation}\label{eq:conductivity}
    \bm\Sigma(\mathbf E) = \sigma_f(\mathbf E)\mathbf f\otimes\mathbf f + \sigma_t(\mathbf E)(\mathbf I - \mathbf f\otimes\mathbf f),
\end{equation}
where $\mathbf f$ is the unit vector pointing in the fiber direction and $\mathbf I$ is the identity matrix. Different field-dependent mechanisms contribute to the effective electrical conductivities along ($\sigma_f$) and across ($\sigma_t$) the myocardial fibers, primarily driven by membrane electroporation and gap-junction modulation.

\subsubsection{Electroporation and cellular orientation}
Exposure of cardiomyocytes to strong electric fields induces the formation of transient pores in the cellular membrane, compromising its integrity, increasing permeability, and facilitating transmembrane ionic exchange. In computational models, electroporated tissue is commonly represented by an increase in electrical conductivity that follows a sigmoidal function of the electric field magnitude \cite{garciasanchez2022}. While conventional models have focused primarily on field strength, the orientation of the electric field relative to the cardiomyocyte influences where and how pores develop, with certain alignments promoting more extensive membrane permeabilization \cite{scuderi2022models,scuderi2023characterization}. To capture both the magnitude- and orientation-dependent aspects of electroporation, we propose the following modeling framework, which explicitly accounts for the effect of field alignment on the induced conductivity changes:
\begin{eqnarray}
    \Delta\sigma_{ep,f}(\mathbf E) & = (\Delta\sigma_f|\cos\theta|)\,\bar{s}(\mathbf E;\alpha_{ep},E_{thr,ep}),\label{eq:ep_f_term}\\
    & \nonumber \\[-0.3cm]
    \Delta\sigma_{ep,t}(\mathbf E) & = (\Delta\sigma_t|\sin\theta|)\,\bar{s}(\mathbf E;\alpha_{ep},E_{thr,ep}),\label{eq:ep_t_term}
\end{eqnarray}
where $\Delta\sigma_{ep,f}$ and $\Delta\sigma_{ep,t}$ are the electrical conductivity variations due to electroporation in the fiber and transverse direction respectively, $\Delta\sigma_f$ and $\Delta\sigma_t$ are the differences of the conductivities between the electroporated and non-electroporated states in the fiber and transverse directions. The angle $\theta$ is defined as the angle between the electric field and the fiber direction, given by
\begin{equation}
    \cos\theta = \frac{\mathbf f\cdot\mathbf E}{\|\mathbf E\|}.
\end{equation}
{Section~\ref{sec:res_angular} examines how the angular factors $|\cos\theta|$ and $|\sin\theta|$ affect lesion shape.}\\
The transition from healthy to electroporated tissue is modeled via a normalized sigmoid function $\bar{s}(\cdot;\cdot)$, with a field threshold for electroporation $E_{thr,ep}$ and a constant $\alpha_{ep}$ that dictates its slope, namely
$$\bar{s}(E) = \frac{s(E)-s(0)}{s(E_{\max}) - s(0)}, \qquad s(E) = e^{-e^{-\alpha(\|E\|-E_{thr})}}, \qquad E_{\max} = \qty{e8}{V\per cm}.$$

\subsubsection{Gap junction modulation}
Cardiomyocytes are electrically coupled along the fiber direction through intercalated discs, which contain gap junctions primarily composed of Cx43 proteins in the case of ventricles. These junctions provide low-resistance pathways for the propagation of action potentials, enabling the myocardium to contract as a single, synchronized unit \cite{Vermij2017}. Under strong external electric fields, as those applied during pulsed field ablation, the transmembrane voltage of individual cardiomyocytes can rise rapidly, triggering voltage-dependent closure of gap junction channels within milliseconds \cite{Bukauskas2004,Maciunas2023}. This transient reduction in intercellular coupling increases the longitudinal resistivity of the tissue, limiting current flow along the fiber direction during pulse train applications. To capture this effect, we represent gap junction closure using a sigmoidal function of the electric field intensity, allowing the conductivity along fibers to decrease progressively as the field strength exceeds a threshold value:
\begin{equation}\label{eq:gj_term}
    \Delta\sigma_{gj,f}(\mathbf E) = \Delta\sigma_{gj}\,\bar{s}(\mathbf E;\alpha_{gj},E_{thr,gj}),
\end{equation}
where the subscript $gj$ denotes the corresponding parameters related to gap junctions that cause changes to the electrical conductivity in the fiber direction. Due to the effect of the gap junction closure, $\Delta\sigma_{gj}\leq 0$. 
The tissue transitions from healthy state to a state with closed gap junctions via a sigmoid function $\bar{s}(\cdot;\cdot)$, with a field threshold for the closure $E_{thr,gj}$ and a constant $\alpha_{gj}$ that dictates its slope.

\subsubsection{Compounded effect}
The overall electrical conductivity of myocardial tissue results from the interplay of two competing mechanisms along the fiber direction: orientation-dependent electroporation, which increases conductivity, and voltage-induced gap junction closure, which reduces it. We capture this combined effect in the fiber-aligned component of the conductivity tensor (see equation~\eqref{eq:conductivity}) as
$$\sigma_f(\mathbf E) = \sigma_{f,0} + \Delta\sigma_{gj,f}(\mathbf E) + \Delta\sigma_{ep,f}(\mathbf E),$$
where $\sigma_{f,0}$ is the baseline conductivity along the fibers, $\Delta\sigma_{gj,f}(\mathbf E)$ accounts for the field-dependent reduction due to gap junction closure using \eqref{eq:gj_term}, and $\Delta\sigma_{ep,f}(\mathbf E)$ represents the conductivity increase induced by electroporation given by \eqref{eq:ep_f_term}. 

In the transverse direction, electroporation is the dominant mechanism, as gap junctions contribute minimally across fibers. Accordingly, the transverse component of the conductivity tensor is expressed as
$$\sigma_t(\mathbf E) = \sigma_{t,0} + \Delta\sigma_{ep,t}(\mathbf E), $$
where $\sigma_{t,0}$ is the baseline transverse conductivity and $\Delta\sigma_{ep,t}(\mathbf E)$ captures the electroporation-induced increase using  \eqref{eq:ep_t_term}. This reflects the concentration of gap junctions at the intercalated discs at the longitudinal cell ends, so that transverse intercellular coupling, and hence its field-dependent modulation, is comparatively small [10]; neglecting it is a simplification that may marginally overestimate the transverse conductivity, an effect negligible relative to the electroporation-induced increase.

Note that the gap-junction term satisfies
$\Delta\sigma_{gj}\le\Delta\sigma_{gj,f}(\mathbf E)\le 0$, so the fiber-direction conductivity is bounded below by
$\sigma_f(\mathbf E)\ge\sigma_{f,0}+\Delta\sigma_{gj}$. Provided the
baseline reduction satisfies $|\Delta\sigma_{gj}|<\sigma_{f,0}$, together
with the non-negative electroporation terms this guarantees
$\sigma_f(\mathbf E)>0$ and $\sigma_t(\mathbf E)>0$. The tensor
$\Sigma(\mathbf E)$ in~(2) then has eigenvalues
$\{\sigma_f(\mathbf E),\sigma_t(\mathbf E),\sigma_t(\mathbf E)\}$ and is
positive definite for every admissible field.

\subsubsection{Boundary conditions}

For the tissue slab used in the parameter sensitivity analysis, the driving potential $V_0$ is imposed on the electrode footprint at the center of the top (epicardial) boundary, within a radius corresponding to the \qty{8}{Fr} catheter. A Robin condition $\bm\Sigma(\mathbf E)\nabla\Phi\cdot\mathbf n = \Phi/R$ with $R=\qty{20}{\ohm\meter\squared}$ is applied on the lateral and bottom boundaries of the slab, following~\cite{Leoni2023}. The value of $R$ was selected so that the resulting field decay is consistent with the width-to-depth ratios reported in~\cite{petras2025single} under the same modeling assumptions, and is kept fixed throughout the sensitivity analysis. The remaining top-boundary surface, outside the electrode footprint, is treated as insulated, $\nabla\Phi\cdot\mathbf n =0$. 

For the open-chest porcine geometry, the driving potential $V_0$ is imposed on the top surface of the catheter electrode placed on the left ventricular epicardium, and a ground condition $\Phi=0$ is prescribed on the outer torso surface, corresponding to the dispersive electrode (neutral patch) positioned on the back of the animal in the experimental setup of~\cite{AmorsFigueras2023}. All remaining external surfaces of the computational domain are treated as electrically insulated through homogeneous Neumann conditions.

\subsection{Lesion assessment}\label{sec:lesion}
The formation of irreversible tissue damage is determined by comparing the
electric field distribution obtained from~\eqref{eq:potential} against a
constant lethal threshold $E_{thr}$. {This electric-field criterion is widely used in PFA models~\cite{Miklavcic2026}. Kos et al.~\cite{Kos2023} estimated lethal thresholds by fitting a model that assumes this criterion to experimental lesion geometries. Those estimates therefore cannot independently validate the criterion. For comparison, we also consider current density as a predictor of irreversible electroporation~\cite{Wittkampf2018}. This criterion defines the lesion as the region where the current density magnitude $\|\mathbf J\|$ exceeds $J_{thr}$.}

To assess the extent of the lesion, the measurements considered include the depth ($D$), the volume $V$, and the width along and across the fibers, as defined by their orientation at the epicardial surface ($W_{along}$ and $W_{across}$ respectively). Following the approach in \cite{petras2025single}, the width-to-depth ratio ($W/D$) is used as an additional morphology descriptor.

\subsection{Ablation protocol}
The ablation is delivered in a monopolar configuration, reproducing the setup of the open-chest experiments in~\cite{AmorsFigueras2023}. The applied waveform is biphasic, delivered at a pulse repetition frequency of \qty{90}{kHz}, with a peak-to-peak amplitude of \qty{1000}{V} and \qty{2000}{V}, corresponding to two distinct sets of experimental lesions.

The proposed model is phenomenological and time-independent: it describes the steady-state electric field distribution obtained from the solution of~\eqref{eq:potential}, without resolving the temporal structure of the pulse train. The field-dependent conductivity mechanisms of Section~\ref{sec:model} are expressed as functions of the local field magnitude rather than of time, and lesion extent is determined by comparing the resulting field magnitude against the lethal threshold, as described in Section~\ref{sec:lesion}. The number of delivered pulses is therefore not an explicit model input; its cumulative effect, together with the waveform and pulse repetition frequency, is absorbed into the calibrated threshold and conductivity-change parameters, which are fitted to the lesion produced by the full delivered train. Consequently, the calibration is protocol-specific and would require re-tuning for a different pulse count or waveform. Accordingly, the field distribution is computed for the peak applied potential, and a voltage level of \qty{1000}{V} or \qty{2000}{V} is imposed at the electrode for all simulations.

\subsection{Parameters}\label{sec:parameters}
All material parameters for the porcine model are specified at a frequency of \qty{100}{kHz}, similar to the experimental pulse repetition frequency of \qty{90}{kHz}. The only exception is the pericardial conductivity, which is taken at \qty{1}{MHz} due to the lack of experimental data at lower frequencies. The electrical conductivities used in the computational model are summarized in Table~\ref{tab:parameters}, with values primarily adopted from~\cite{petras2025single}.

{\renewcommand{\arraystretch}{1.5}
\begin{table}[h!]
    \centering
    \caption{Summary of the electrical conductivity parameters of our computational model.}
    \begin{tabular}{p{3.2cm}|c|c}
        Type & Value (\qty{}{S\per m}) & Reference \\ \hline
        Torso & 0.264 & \cite{Gabriel2009}\\
        Bones & $10^{-2}$ & \cite{Gabriel1996} \\
        Lungs & 0.12 & \cite{Gabriel2009}\\
        Blood & 1.2 & \cite{s19051095}\\
        Cardiac tissue  & & \\
        \qquad Along fibers ($\sigma_{f,0}$) & 0.53 & \cite{995686,tsai2003in}\\
        \qquad Across fibers ($\sigma_{t,0}$) & 0.35 & \cite{995686,tsai2003in}\\
        Pericardium \qquad\qquad\qquad\quad & 0.17 & \cite{NICT}\\
        Electrode & \qty{4.1e7}{} & \cite{Sun2023}\\
        Thermistor & $10^{-5}$ & \cite{Petras2019}\\
        Air & $10^{-12}$ & 
    \end{tabular}
    \label{tab:parameters}
\end{table}}

The scaling parameter of the sigmoidal function governing electroporation, $\alpha_{ep}=\qty{e-2}{cm\per V}$, follows the value proposed in~\cite{garciasanchez2022}.

The remaining model parameters, namely $E_{thr,ep}$, $\Delta\sigma_f$, $\Delta\sigma_t$,
$\Delta\sigma_{gj}$, $E_{thr,gj}$ and $\alpha_{gj}$, are not directly available
for PFA conditions and are calibrated (Section~\ref{sec:calibration}) to reproduce
lesion geometries consistent with the experimental observations reported in \cite{petras2025single}.
Their influence on lesion morphology, together with that of the baseline
anisotropy ratio $r$, is first quantified in the sensitivity analysis of
Section~\ref{sec:UQ}.

\subsection{Parameter sensitivity analysis}\label{sec:UQ_methods}
To quantify the influence of the model parameters on lesion morphology, we perform a variance-based global sensitivity analysis using a polynomial chaos expansion (PCE) surrogate model built on the idealized tissue slab geometry described in Section~\ref{sec:geometry}. Seven uncertain parameters are considered: 
\begin{itemize}
    \item $E_{thr,ep}$: electroporation threshold,\\[-0.3cm]
    \item $\Delta\sigma_f$: electroporation-induced conductivity changes along fibers,\\[-0.3cm]
    \item $\Delta\sigma_t$: electroporation-induced conductivity changes across fibers,\\[-0.3cm]
    \item $c_{gj}$: fraction 
of the baseline fiber conductivity reduction due to gap-junction modulation, $\Delta\sigma_{gj}=-c_{gj}\,\sigma_{f,0}$, \\[-0.3cm]
    \item $E_{thr,gj}$: gap-junction closure sigmoid threshold, \\[-0.3cm]
    \item $\alpha_{gj}$: gap-junction closure sigmoid slope,\\[-0.3cm]
    \item $r=\sigma_{f,0}/\sigma_{t,0}$: baseline conductivity anisotropy ratio.
\end{itemize}
The ranges of the sampled parameters are summarized in Table~\ref{tab:pce_ranges} and were selected to span physiologically plausible values while remaining consistent with the available literature. Uniform distributions are assumed throughout, reflecting the absence of direct measurements of these quantities under PFA conditions and avoiding an unwarranted prior preference within each interval. The lethal electroporation threshold $E_{thr,ep}$ is varied between \qty{300}{V\per cm} and \qty{1000}{V\per cm}, bracketing the values reported for cardiac tissue in~\cite{petras2025single,Kos2023}. The electroporation-induced conductivity increments $\Delta\sigma_f$ and $\Delta\sigma_t$ are sampled from zero (no change) up to \qty{0.4}{S\per m} and \qty{0.7}{S\per m} respectively, with the transverse range chosen to encompass the increase reported in~\cite{garciasanchez2022} and the the fiber-direction range kept narrower, consistent with the smaller pore aggregation area expected along the fiber direction~\cite{scuderi2023characterization}. The gap-junction conductivity reduction is parameterized as a fraction of the baseline fiber conductivity, $\Delta\sigma_{gj}$ with $c_{gj}\in[0,0.95]$; the upper bound is kept strictly below unity so that the fiber-aligned conductivity remains positive under full gap-junction closure, guaranteeing a positive-definite conductivity tensor~\eqref{eq:conductivity}. The associated closure threshold $E_{thr,gj}$ is varied between \qty{200}{V\per cm} and \qty{1000}{V\per cm}, and its sigmoidal slope $\alpha_{gj}$ between \qty{e-3}{cm\per V} and \qty{e-2}{cm\per V}. Finally, the baseline conductivity anisotropy ratio $r$ is sampled between $1.0$ (isotropic) and $2.0$, encompassing the ratios reported in \cite{itis,tsai2003in}, with the two baseline conductivities reconstructed from $r$ while holding their geometric mean fixed to the isotropic value of pig cardiac tissue~\cite{995686}.

The quantities of interest are the lesion depth $D$, the widths along and across the epicardial fibers ($W_{along}$ and $W_{across}$), and the lesion volume $V$. A fourth-order total-degree polynomial basis is employed, with the expansion coefficients estimated by least-squares regression. The surrogate is trained using a variance-based adaptive sequential sampling strategy~\cite{Novk2021}, in which new evaluation points are selected through the $\Theta$-criterion to minimize the surrogate variance. In total, 800 samples are used for training and 200 independent samples for testing, corresponding to an 80--20 split. The goodness of fit is assessed through the coefficient of determination on the training data ($R^2_{train}$), the predictive capability through the leave-one-out error ($\varepsilon_{LOO}$), and the generalization error through the mean absolute error (MAE) computed on the independent testing set. First- and total-order Sobol indices are then obtained analytically from the fitted PCE to rank the relative contribution of each parameter to the variability of each quantity of interest. 

To disentangle the contribution of the remaining parameters from that of the
dominant electroporation threshold, the fitted expansion is additionally
conditioned on fixed values of $E_{thr,ep}$. Because the polynomial basis is
orthonormal in independent inputs, fixing one input yields a valid reduced
expansion in the remaining variables, whose Sobol indices again follow
analytically; these are evaluated at $E_{thr,ep} = 400$, $600$ and $800$~V/cm.
The accuracy of the conditioned expansion at each threshold is verified against
an independent set of full-model solves generated with $E_{thr,ep}$ held fixed.

{\renewcommand{\arraystretch}{1.4}
\begin{table}[h]
    \centering
    \caption{Parameters varied in the sensitivity analysis, with their ranges and units. All parameters follow a uniform distribution over the stated interval.}
    \begin{tabular}{l l c l}
        \hline
        Parameter & Description & Range & Unit \\ \hline
        $E_{thr,ep}$ & Electroporation threshold & $[300,\,1000]$ & \unit{V\per cm} \\
        $\Delta\sigma_f$ & EP conductivity increase (fiber) & $[0,\,0.4]$ & \unit{S\per m} \\
        $\Delta\sigma_t$ & EP conductivity increase (transverse) & $[0,\,0.7]$ & \unit{S\per m} \\
        $c_{gj}$ & GJ reduction (fraction of $\sigma_{f,0}$) & $[0,\,0.95]$ & -- \\
        $E_{thr,gj}$ & Gap-junction closure threshold & $[200,\,1000]$ & \unit{V\per cm} \\
        $\alpha_{gj}$ & Gap-junction sigmoid slope & $[10^{-3},\,10^{-2}]$ & \unit{cm\per V} \\
        $r$ & Baseline anisotropy $\sigma_{f,0}/\sigma_{t,0}$ & $[1.0,\,2.0]$ & -- \\ \hline
    \end{tabular}
    \label{tab:pce_ranges}
\end{table}}

\subsection{{Reduced model formulations}}\label{sec:variants}
{To assess the contribution of the orientation factors and of the gap-junction term, the full model is compared with two reduced formulations.}

{\emph{(i) Without orientation factors.} The factors $|\cos\theta|$ and $|\sin\theta|$ in~\eqref{eq:ep_f_term}-\eqref{eq:ep_t_term} are set to one. All other terms are retained. This comparison is performed on the tissue slab geometry (Section~\ref{sec:geometry_slab}).}

{\emph{(ii) Without gap-junction closure.} The gap-junction term is removed ($\Delta\sigma_{gj}=0$) from the calibrated porcine model (Section~\ref{sec:calibration}). All other parameters are first kept at their calibrated values. The transverse increment $\Delta\sigma_t$ is then varied. During electroporation pulses, the conductivity of soft animal tissues can increase by up to a factor of about 3 to 6~\cite{Ivorra2009}. We therefore set $\Delta\sigma_t$ so that the maximum transverse conductivity, $\sigma_t+\Delta\sigma_t$, is one to six times its baseline value ($\Delta\sigma_t$ from 0 to \qty{1.75}{S\per m}). The upper bound of the sensitivity analysis, \qty{0.7}{S\per m}, corresponds to a factor of three. In each case, the lesion threshold is adjusted so that the lesion depth on the $0^\circ$ plane equals that of the full model.}

\section{Results}

The simulations were conducted using our in-house developed AblaFEMx
library, which is built on the open-source FEniCSx software
(\url{https://fenicsproject.org}). An open-access version of the library can
be found at \url{https://linzlabinsilmed.github.io/}. The nonlinear field
problem~(1) is discretized with linear Lagrange (P1) tetrahedral elements and
solved with a PETSc Newton line-search
method using relative and absolute tolerances of $10^{-8}$ and $10^{-10}$ respectively. Each Newton step is solved with the GMRES Krylov method
preconditioned by the BoomerAMG algebraic multigrid of \texttt{hypre}, with a
linear relative tolerance of $10^{-10}$. The Newton iteration is initialized from the solution of the corresponding linear problem, obtained with the baseline conductivities, and converges in less than 10 iterations for all computed cases of this manuscript. The sensitivity analysis was carried
out with the UQpy library \cite{UQpy2020}, and post-processing of the lesion metrics with
ParaView.

\subsection{Mesh convergence analysis}\label{sec:mesh_convergence}
To test the fineness of the mesh required for the simulations, we use 7 different levels of mesh refinement at the adaptive mesh employed in the slab geometry. The convergence is assessed at the level of the quantities of interest, particularly at the lesion depth, width along and across the epicardial fibers, as well as the lesion volume. The results are summarized in Table~\ref{tab:mesh_convergence}. Following the convergence analysis, we observe that beyond the L4 level of refinement, lesion volume is affected by the mesh, while the other quantities are mostly unaffected. Thus, for the next sections, we consider L5, which gives a good balance of volume change with respect to the finest mesh, while maintaining the depth and minimum and maximum widths nearly constant.

\begin{table}[htbp]
  \centering
  \caption{Mesh convergence study. All prescribed element sizes are scaled by a
           common factor, so the meshes are self-similar (grading preserved) with
           refinement ratio of $\sqrt{2}$ per level. $h_{\mathrm{elec}}$ is the
           target mesh size on the electrode footprint and $h_{\mathrm{ref}}$ that
           inside the 8~mm hemispherical refinement region enclosing the lesion (as described in Section~\ref{sec:geometry_slab});
           the far-field size is $8h_{\mathrm{ref}}/1.8$. Linear tetrahedra are
           used throughout, hence the number of degrees of freedom per field
           equals the number of nodes. $\varepsilon_{V}$ is the relative
           deviation of the lesion volume from the finest level L7.}
  \label{tab:mesh_convergence}
  \small
  \setlength{\tabcolsep}{4pt}
  \begin{tabular}{lcccc|ccccc}
    \hline
    & \multicolumn{4}{c|}{Mesh} & \multicolumn{5}{c}{Quantities of interest} \\
    Level & $h_{\mathrm{elec}}$ & $h_{\mathrm{ref}}$ & Nodes & Tetrahedra
          & D & W$_{along}$ & W$_{across}$
          & V & $\varepsilon_{V}$  \\
          & (mm) & (mm) & (--) & (--)
          & (mm) & (mm) & (mm) & (mm$^3$) & (\%)  \\
    \hline
    L1 & 0.7000 & 1.800 & 1,306 & 6,263 & 5.1 & 9.3 & 10.7 & 264.4 & 11.2  \\
    L2 & 0.4950 & 1.273 & 2,939 & 14,596 & 5.1 & 9.6 & 10.9 & 267.9 & 12.7 \\
    L3 & 0.3500 & 0.900 & 6,046 & 30,403 & 5.1 & 9.4 & 10.8 & 259.4 &  9.1 \\
    L4 & 0.2475 & 0.636 & 16,179 & 85,390 & 5.0 & 9.4 & 10.6 & 251.8 &  5.9 \\
    L5 & 0.1750 & 0.450 & 34,876 & 187,378 & 5.0 & 9.3 & 10.6 & 245.2 &  3.2 \\
    L6 & 0.1238 & 0.318 & 107,726 & 596,014 & 5.0 & 9.2 & 10.5 & 240.9 &  1.3  \\
    L7 & 0.0875 & 0.225 & 247,711 & 1,392,088 & 5.0 & 9.2 & 10.5 & 237.7 &  0.0 \\
    \hline
  \end{tabular}
\end{table}

\subsection{Parameter sensitivity analysis}\label{sec:UQ}

\medskip
The fitted surrogate reproduces the training data with $R^2_{train}$ above
$99.3\%$ and a leave-one-out error of $1\%$ or less; on the independent test set
the mean absolute error is at most $0.1$~mm for the length metrics and about
$3$~mm$^3$ for the volume (Table~\ref{tab:pce_error}).

{\renewcommand{\arraystretch}{1.5}
\begin{table}[h]
    \centering
    \caption{Predictive accuracy of the PCE surrogate for each quantity of
    interest (QoI). Goodness of fit to the training data
    ($R^2_{train}$), leave-one-out error ($\varepsilon_{LOO}$) and mean absolute
    error (MAE) on the independent testing set over the full parameter domain.
    MAE of the conditioned expansion evaluated at the three fixed
    electroporation thresholds $E_{thr,ep}$ reported in Fig.~\ref{fig:UQ_analysis}(B,C),
    each assessed against an independent set of full-model evaluations.}
    \begin{tabular}{ll|ccc|ccc}
         \multirow{2}{*}{QoI} & \multirow{2}{*}{Unit} & \multicolumn{3}{c|}{Full $PCE$ model} & \multicolumn{3}{c}{MAE at $E_{thr,ep}$ (V/cm)} \\
         & & $R^2_{train}$ & $\varepsilon_{LOO}$ & MAE & 400 & 600 & 800 \\ \hline
         $D$        & \unit{mm}       & 99.8\% & 0.3\% & 0.04 & 0.03 & 0.04 & 0.03 \\
         $W_{along}$ & \unit{mm}       & 99.3\% & 1.0\% & 0.1  & 0.1 & 0.08 & 0.07 \\
         $W_{across}$ & \unit{mm}       & 99.9\% & 0.2\% & 0.06 & 0.04 & 0.05 & 0.05 \\
         $V$        & \unit{mm\cubed} & 99.9\% & 0.2\% & 2.9  & 3.1 & 3.0 & 2.1 \\
    \end{tabular}
    \label{tab:pce_error}
\end{table}}

\begin{figure*}[h!]
    \centering
    \includegraphics[width=\linewidth]{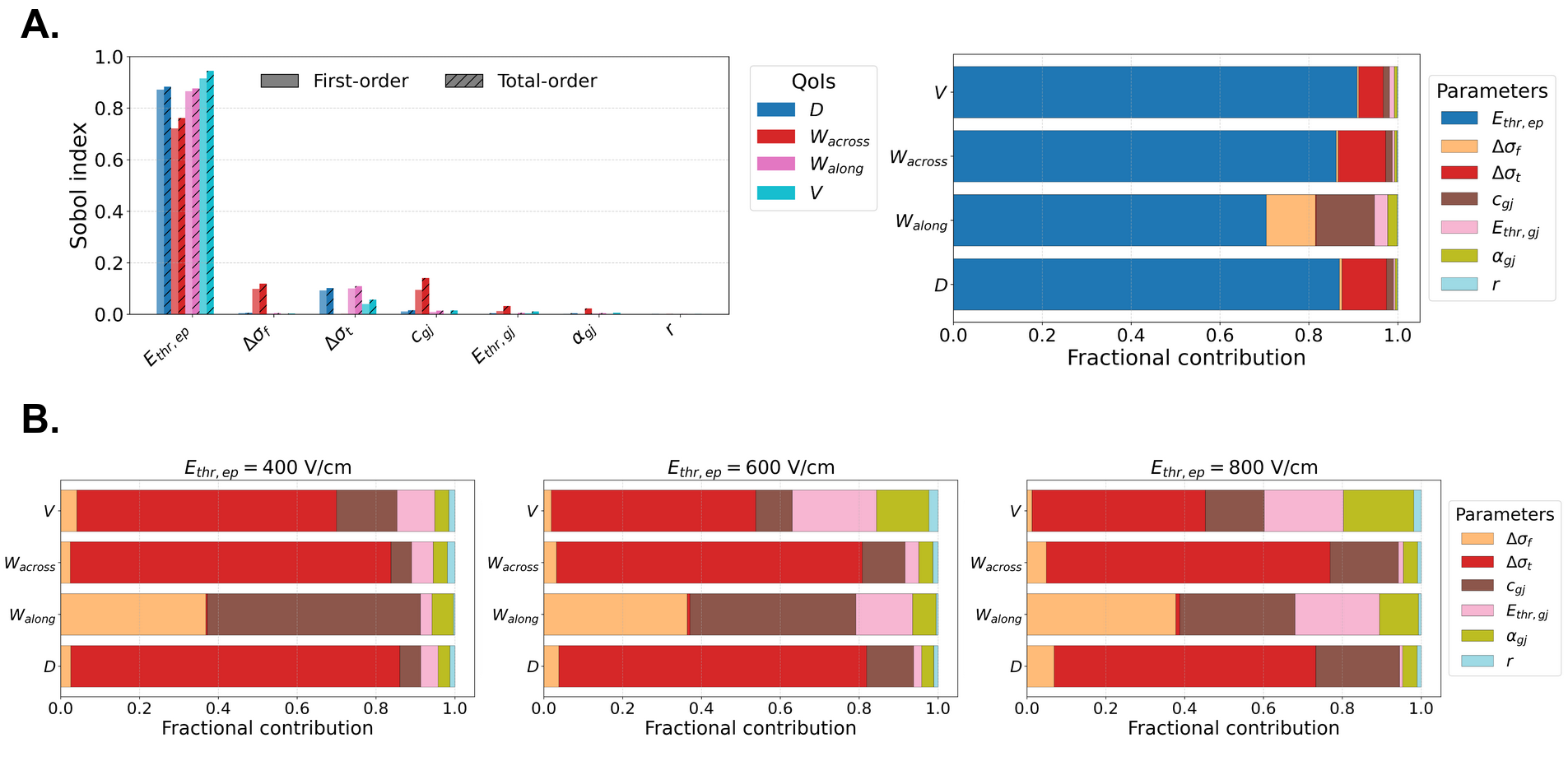}
    \includegraphics[width=\linewidth]{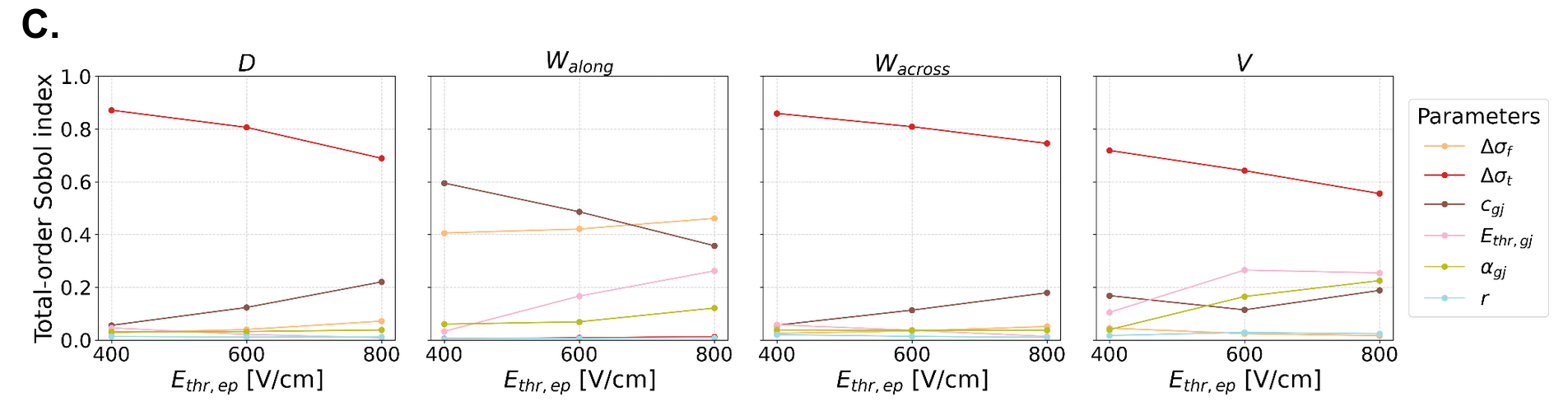}
    \caption{Variance-based global sensitivity analysis of the PCE surrogate.
\textbf{(A)} Full surrogate, including the electroporation threshold $E_{thr,ep}$
among the seven uncertain parameters. The bar plot (left) reports the first- and
total-order Sobol indices of each parameter for the four quantities of
interest---lesion depth $D$, widths across and along the epicardial fibers
($W_{across}$, $W_{along}$) and volume $V$---while the stacked bars (right) give
the fractional contribution of each parameter to the total Sobol index of each
quantity of interest. \textbf{(B)} Fractional contributions obtained by
conditioning the same surrogate on a fixed electroporation threshold, shown for
three representative values ($E_{thr,ep} = 400$, $600$ and $800$~V/cm) to isolate
the influence of the remaining parameters. \textbf{(C)} Total-order Sobol indices
of the remaining parameters as a function of the fixed electroporation threshold
$E_{thr,ep}$, shown separately for each quantity of interest.}
    \label{fig:UQ_analysis}
\end{figure*}

The sensitivity analysis identifies the electroporation threshold $E_{thr,ep}$ as
the dominant parameter for all four lesion-size metrics
(Fig.~\ref{fig:UQ_analysis}A), consistent with its role in setting the extent of
irreversible tissue damage. The remaining sensitivity is quantity-specific: the
along-fiber width $W_{along}$ is the most sensitive to the other parameters,
whereas the depth $D$, the across-fiber width $W_{across}$ and the volume $V$ draw
their secondary variability chiefly from the transverse conductivity change
$\Delta\sigma_t$. The baseline anisotropy ratio $r$ contributes negligibly to
every quantity of interest, indicating that lesion morphology is governed by the
field-dependent conductivity changes rather than by the baseline anisotropy of
the tissue.

Conditioning the surrogate on fixed values of $E_{thr,ep}$
($400$, $600$ and \qty{800}{V\per cm}) isolates the remaining parameters
(Fig.~\ref{fig:UQ_analysis}B). Across the three thresholds, $\Delta\sigma_f$ and
$c_{gj}$ jointly govern the along-fiber width, reflecting the competing effects of
electroporation-induced increase and gap-junction-mediated reduction in the
fiber-direction conductivity, whereas the transverse change $\Delta\sigma_t$
dominates lesion depth, across-fiber width and volume, with moderate contributions
from the gap-junction parameters ($c_{gj}$, $E_{thr,gj}$ and $\alpha_{gj}$). The
per-threshold errors remain comparable to the full-domain values
(Table~\ref{tab:pce_error}), confirming that the conditioned results are reliable
across the $E_{thr,ep}$ range. Finally, Fig.~\ref{fig:UQ_analysis}C shows that
the total-order Sobol indices vary smoothly with the fixed threshold: $\Delta\sigma_t$
remains the leading contributor for $D$ and $V$, while for $W_{across}$ its dominance narrows as $E_{thr,ep}$ increases.

\subsection{Model experimental calibration}\label{sec:calibration}
To confirm the framework's ability to qualitatively reproduce experimental outcomes, the model is calibrated using the geometry described in Section~\ref{sec:geometry} that mimics the open-chest experimental setup in \cite{AmorsFigueras2023}. Following our parameter sensitivity analysis, we tune the relevant model parameters to match the experimentally observed lesions in \cite{petras2025single}. We consider lesions on the left ventricular epicardium, which feature a width-to-depth ratio ranging from 1 to 1.9 for the \qty{1000}{\V} and from 0.9 to 1.3 for the \qty{2000}{\V} protocol.

\begin{figure}[h]
    \centering
    \includegraphics[width=\linewidth]{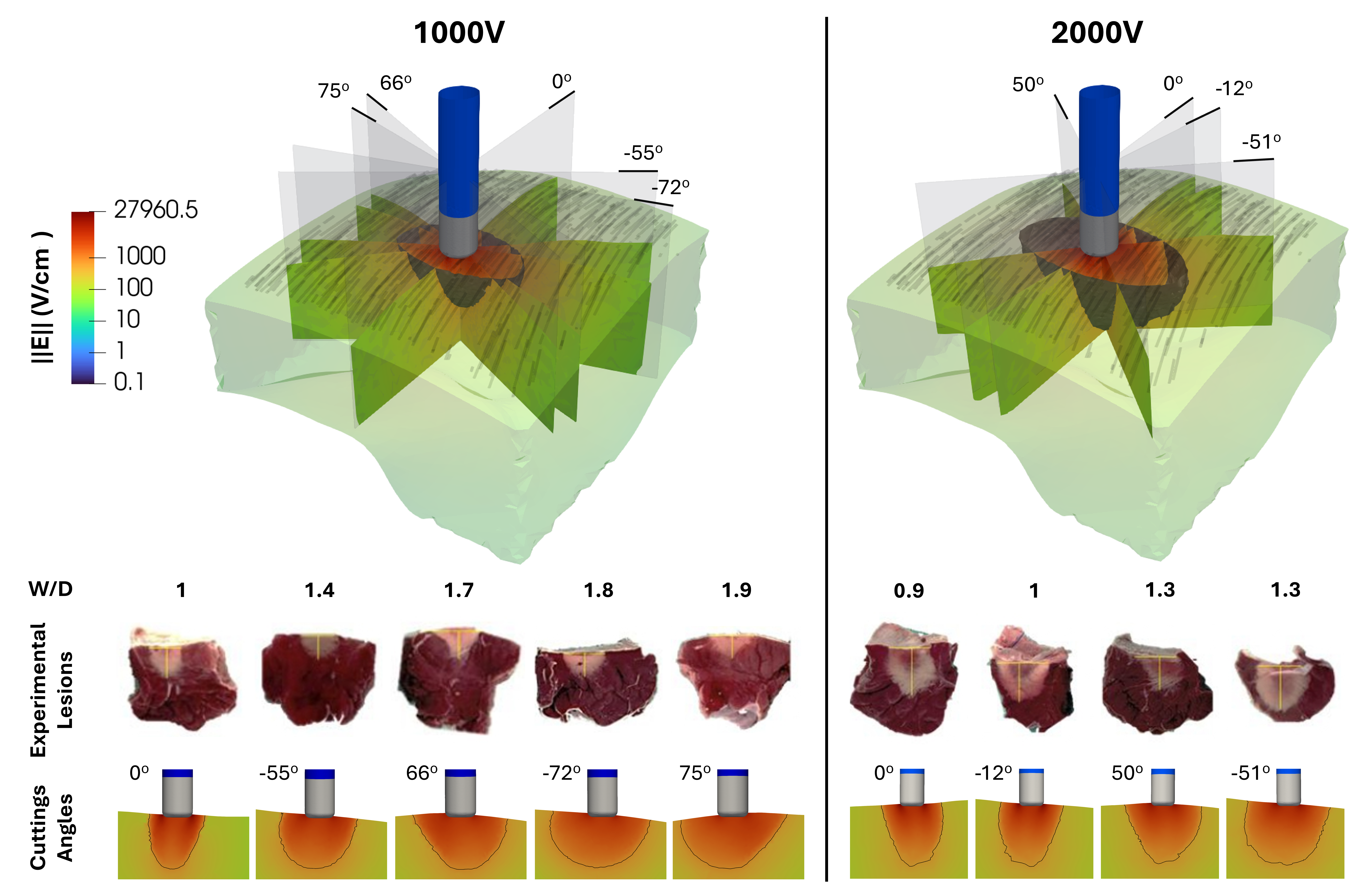}
    \caption{
    Simulated lesions of the calibrated model for \qty{1000}{\V} (\textbf{left}) and \qty{2000}{\V} (\textbf{right}) protocols. 
     \textbf{Top:} Three-dimensional renderings of the electric-field magnitude $\|\mathbf{E}\|$, with grey planes highlighting selected cross-sections and epicardial fibers shown on the tissue surface. \textbf{Middle:} Photographs of the experimentally sectioned tissue from \cite{petras2025single} (Supplementary Material), labelled by their width-to-depth ratio $W/D$. \textbf{Bottom:} Cross-sections of the simulated lesion (black line) at the selected cutting planes.}
    \label{fig:lesions}
\end{figure}

The model parameters are tuned to match the smallest experimentally observed width-to-depth ratio in \cite{petras2025single}, measured on the plane aligned with the local fiber orientation (marked as $0^{\circ}$), while reaching a depth equal to the median value across the experimental lesions. The selected parameters are $E_{thr,ep}=\qty{400}{\V\per cm}$, $\Delta\sigma_f=\qty{0.05}{S\per m}$, $\Delta\sigma_t=\qty{0.28}{S\per m}$, $E_{thr,gj}=\qty{700}{\V\per cm}$, $\alpha_{gj}=\qty{7e-3}{cm\per V}$, and $\Delta\sigma_{gj}=\qty{-0.50}{S\per m}$. The electric field threshold for the identification of the computational lesion is \qty{600}{\V\per cm}. Since the resulting calibrated lesion is asymmetric, its width-to-depth ratio ($W/D$) depends on the cutting plane; rotating the plane away from the fiber direction yields a range of ratios from a single simulated lesion per protocol. Fig.~\ref{fig:lesions} shows that, for an appropriate cutting-plane orientation, the simulated cross-sectional lesion shape closely captures the experimentally observed lesion cuts from \cite{petras2025single}.

The parameterization process prioritizes the use of available literature values where possible. Specifically, the lethal electroporation threshold is chosen {within the range estimated by Kos et al.~\cite{Kos2023} using an electric-field-based model}. We choose a smaller change in electrical conductivity along the fiber direction induced by electroporation ($\Delta\sigma_f$) compared to the transverse one ($\Delta\sigma_t$) because the pores created in this direction are aggregated in a much smaller area compared to the transverse direction \cite{scuderi2023characterization}, suggesting they should have a smaller impact. The remaining parameters are tuned to match the experimental lesions.

\begin{figure*}[h]
    \centering
    \includegraphics[width=\linewidth]{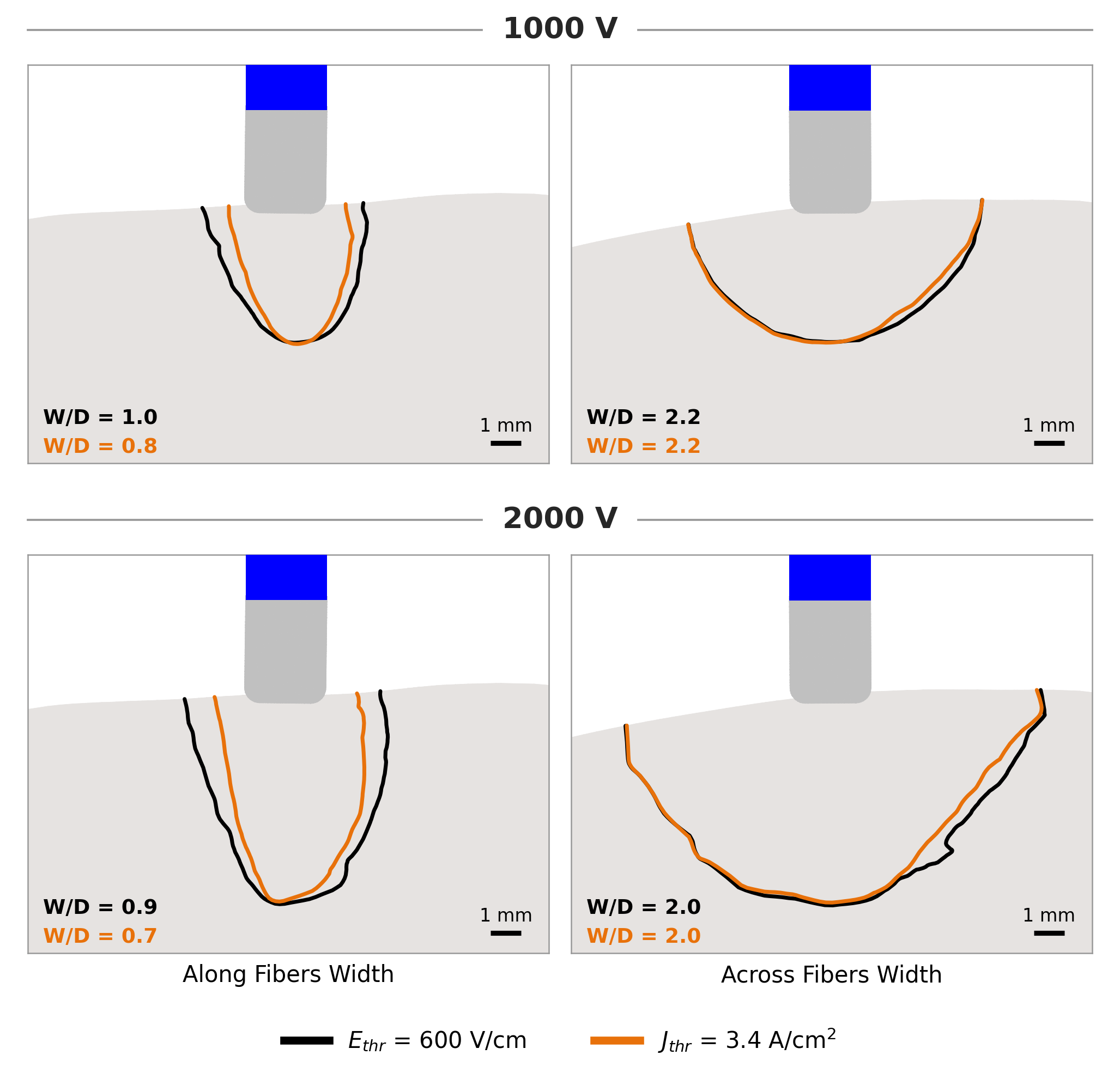}
    \caption{{Lesion of the calibrated model at \qty{1000}{V} (top) and \qty{2000}{V} (bottom), on the planes containing the catheter axis along ($0^\circ$, left) and across ($90^\circ$, right) the epicardial fibers. The contours show the electric-field criterion ($\|\mathbf E\|=\qty{600}{V\per cm}$, black) and the current-density criterion ($\|\mathbf J\|=\qty{3.4}{A\per cm\squared}$, orange). The width-to-depth ratio $W/D$ is reported for each contour in the corresponding color.}}
    \label{fig:criterion}
\end{figure*}

{For comparison, we also applied the current-density criterion (Section~\ref{sec:lesion}) to assess lesion metrics in the calibrated model. A single threshold, $J_{thr}=\qty{3.4}{A\per cm\squared}$, gives nearly the same lesion depth as the electric-field criterion at both voltages (difference below \qty{0.1}{mm} on the $0^\circ$ plane). Fig.~\ref{fig:criterion} shows that the lesion profiles are nearly identical across the fibers ($90^\circ$ plane). Along the fibers ($0^\circ$ plane), the current-density criterion gives a narrower profile. On this plane, $W/D$ decreases from 1.0 to 0.8 at \qty{1000}{V} and from 0.9 to 0.7 at \qty{2000}{V}. The lesion is asymmetric with both criteria.}

\subsection{{Influence of the orientation factors}}\label{sec:res_angular}
\begin{figure}[h]
    \centering
    \includegraphics[width=\linewidth]{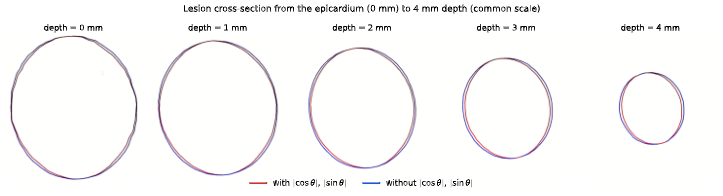}
    \caption{{Lesion cross-sections parallel to the epicardial sections, from the surface (\qty{0}{mm}) to \qty{4}{mm} depth. Red contours include the orientation factors $|\cos\theta|$ and $|\sin\theta|$. Blue contours show the same model with both factors set to one.}}
    \label{fig:angular}
\end{figure}

{To test the effect of the orientation factors $|\cos\theta|$ and $|\sin\theta|$, we ran a reduced model without them on the tissue slab geometry (reduced model formulation (i), Section~\ref{sec:variants}). Fig.~\ref{fig:angular} compares the lesion cross-sections parallel to the epicardium obtained with the two models. The contours nearly overlap at all depths, with only small differences in the deepest sections. Removing the orientation factors therefore has a limited effect on the lesion. This result refers to the spherical-cell factors used here; their role as a basis for more realistic cell shapes is discussed in Section~\ref{sec:discussion}.}

\subsection{{Role of the fiber-direction conductivity reduction}}\label{sec:res_nogj}

{To assess the contribution of gap-junction closure to lesion asymmetry, we removed the gap-junction term from the calibrated porcine model (formulation (ii), Section~\ref{sec:variants}). We initially kept all other parameters, including the lesion thresholds, fixed.}

{Under these conditions, the pronounced lesion asymmetry was lost. With both lesion criteria, $W/D$ became nearly equal along and across the fibers. At \qty{1000}{V}, $W/D$ along the fibers increased from 1.0 to 2.1 with the electric-field criterion and from 0.8 to 2.1 with the current-density criterion. At \qty{2000}{V}, the corresponding increases were from 0.9 to 1.9 and from 0.7 to 1.8.}

{We then increased the maximum transverse conductivity from one to six times its baseline value, adjusting the threshold in each case to match the calibrated depth (Table~\ref{tab:nogj}). With the electric-field criterion, $W/D$ along the fibers decreased from 2.3 ($\times1$) to 1.7 ($\times6$) at \qty{1000}{V} and from 2.0 to 1.4 at \qty{2000}{V}. It remained above the calibrated values (1.0 and 0.9) in all cases.}

{With the current-density criterion, $W/D$ decreased more strongly, from 2.7 ($\times1$) to 1.1 ($\times6$) at \qty{1000}{V} and from 2.5 to 0.9 at \qty{2000}{V}, but remained above the calibrated values of the same criterion (0.8 and 0.7).}

{\renewcommand{\arraystretch}{1.3}
\begin{table}[h]
    
    \centering
    \caption{$W/D$ on the $0^\circ$ plane for the calibrated model and without gap-junction closure (GJ). $\sigma_t$ increase: $(\sigma_t+\Delta\sigma_t)/\sigma_t$. Without GJ, the threshold is set so that the depth equals the calibrated one (\qty{4.5}{mm} at \qty{1000}{V}, \qty{6.9}{mm} at \qty{2000}{V}).}
    \begin{tabular}{l|cc|cc|cc}
        \hline
        & $\sigma_t$ increase & $\Delta\sigma_t$ & \multicolumn{2}{c|}{\qty{1000}{V}} & \multicolumn{2}{c}{\qty{2000}{V}} \\
        Model & (-) & (\unit{S\per m}) & Threshold & $W/D$ & Threshold & $W/D$ \\ \hline
        \multicolumn{7}{c}{\textbf{Electric-field criterion} ($E_{thr}$ in \unit{V\per cm})} \\ \hline
        Calibrated, with GJ & $\times1.8$ & 0.28 & 600 & 1.0 & 600 & 0.9 \\ \hline
        \multirow{6}{*}{Without GJ}  & $\times1$ & 0.00 & 408 & 2.3 & 421 & 2.0 \\
                                     & $\times2$ & 0.35 & 480 & 1.9 & 507 & 1.7 \\
                                     & $\times3$ & 0.70 & 493 & 1.8 & 526 & 1.6 \\
                                     & $\times4$ & 1.05 & 497 & 1.8 & 533 & 1.5 \\
                                     & $\times5$ & 1.40 & 498 & 1.7 & 538 & 1.5 \\
                                     & $\times6$ & 1.75 & 498 & 1.7 & 540 & 1.4 \\ \hline
        \noalign{\vskip 6pt}
        \hline
        \multicolumn{7}{c}{\textbf{Current-density criterion} ($J_{thr}$ in \unit{A\per cm\squared})} \\ \hline
        Calibrated, with GJ & $\times1.8$ & 0.28 & 3.4 & 0.8 & 3.4 & 0.7 \\ \hline
        \multirow{6}{*}{Without GJ}  & $\times1$ & 0.00 & 1.4 & 2.7 & 1.5 & 2.5 \\
                                     & $\times2$ & 0.35 & 2.8 & 1.9 & 3.0 & 1.7 \\
                                     & $\times3$ & 0.70 & 4.0 & 1.5 & 4.5 & 1.3 \\
                                     & $\times4$ & 1.05 & 5.3 & 1.3 & 5.9 & 1.1 \\
                                     & $\times5$ & 1.40 & 6.5 & 1.2 & 7.3 & 1.0 \\
                                     & $\times6$ & 1.75 & 7.6 & 1.1 & 8.5 & 0.9 \\ \hline
    \end{tabular}
    \label{tab:nogj}
\end{table}}

\section{Discussion}\label{sec:discussion}
This work introduces the first computational framework that explicitly integrates gap-junction closure into the modeling of cardiac PFA. While the importance of gap junctions in cardiac electrophysiology has been previously recognized \cite{Castellvi2025}, no existing PFA models have directly incorporated their contribution. Gap junctions, primarily composed of connexin-43 (Cx43) in ventricular cardiomyocytes, are central to intercellular electrical coupling and synchronized contraction \cite{Vermij2017}. Under the intense electric fields generated during PFA, transmembrane potentials can rapidly exceed \qty{200}{mV}, triggering voltage-gated closure of these channels within milliseconds \cite{Bukauskas2004}. Such decoupling transiently increases longitudinal resistivity, limiting current propagation along the fibers and thereby influencing lesion morphology.

{Without gap-junction closure, the asymmetry along the fibers is lost: the simulated lesion becomes round and shallower, with nearly equal $W/D$ along and across the fibers (Section~\ref{sec:res_nogj}). The calibrated asymmetry therefore requires a mechanism that reduces the conductivity along the fibers. With the electric-field criterion, increasing the transverse conductivity up to six times its baseline value, the upper end of the increases reported during the pulses~\cite{Ivorra2009}, does not recover the calibrated lesion shape. With the current-density criterion, a similar $W/D$ is obtained at five to six times the baseline value. However, this requires a lesion threshold about 2 to 2.5 times higher than the calibrated one, and a maximum transverse conductivity about 1.5 to 1.8 times that of blood. Gap-junction closure explains the asymmetry with a single mechanism at both voltages and with both criteria. Its magnitude ($\Delta\sigma_{gj}=\qty{-0.50}{S\per m}$), however, is calibrated, not measured. It should be read as an effective tissue-scale value, which may include other acute processes and needs experimental confirmation.}

Beyond direct voltage effects, calcium-mediated modulation may also contribute to gap-junctional uncoupling. Electroporation-induced calcium influx occurs on a sub-millisecond timescale \cite{Thompson2014} and is known to reduce connexin-mediated coupling \cite{Peracchia2024}. However, calcium-driven closure typically develops over seconds, suggesting it may primarily contribute to post-ablation electrical stunning rather than to the immediate lesion formation during pulse delivery. Further investigations, explicitly modeling calcium-dependent gap-junction dynamics, are required to quantify this delayed contribution and its spatial extent.

In addition to gap-junction effects, the proposed model accounts for orientation-dependent electroporation, linking conductivity changes to the alignment between the electric field and the local myocardial fibers. Earlier models often considered only parallel and perpendicular field orientations \cite{orovi2010,Miklavi2024}, whereas experimental and microscopic evidence shows that the angle between field direction and cellular orientation  determines pore localization and density \cite{scuderi2022models,Ye2024}. {In the present model this angular dependence has only a limited influence on the lesion (Section~\ref{sec:res_angular}). This is expected, because the factors $|\cos\theta|$ and $|\sin\theta|$ describe the simplest case of a spherical cell. Cardiomyocytes are elongated, and for elongated cells, such as ellipsoids, the induced transmembrane voltage depends more strongly on the angle between the field and the cell axis. The orientation factors are therefore kept not for their effect in this configuration, but because they set the place in the model where a cell-shape-dependent angular response enters. A more realistic dependence, for example one derived for ellipsoidal cells, can replace $|\cos\theta|$ and $|\sin\theta|$ in~\eqref{eq:ep_f_term}-\eqref{eq:ep_t_term} without changing the rest of the formulation, and may give a larger effect of fiber orientation on the lesion.}

Experimental studies have reported lesion width-to-depth ratios between 0.6 and 1.9 under comparable monopolar configurations \cite{Nakagawa2024,Verma2022,AmorsFigueras2023}. Previous computational frameworks could capture only part of this range: for example, the  model in \cite{Castellvi2025} achieved a ratio of about 1.2, while other works matched lesion volumes but not their geometric proportions \cite{Miklavi2024}. The present approach is capable of reproducing experimentally observed width-to-depth ratios by incorporating the competing fiber-direction effects of electroporation-induced conductivity increase and gap-junction-mediated conductivity reduction. This dual-mechanism formulation thus offers a mechanistic explanation for asymmetric lesion morphologies. Importantly, experimental lesion assessments typically report a single histological cross-section whose orientation is generally chosen without reference to the local fiber direction. Because the underlying lesion is intrinsically three-dimensional and asymmetric, distinct cutting planes through the same lesion yield different apparent width-to-depth ratios. Our simulations reproduce this behavior: sectioning a single asymmetric lesion along different planes relative to the fibers recovers a family of cross-sectional morphologies that spans much of the experimentally reported range. The residual variability is consistent with factors not captured here, most notably electrode-tissue contact (Section~\ref{sec:limitations}), whose modulation of the delivered field would be expected to extend the accessible range further. This motivates the central hypothesis of the present work, namely that many of the diverse lesion shapes reported across studies need not be distinct outcomes but may instead be two-dimensional sections of one underlying asymmetric three-dimensional lesion.

{The lesion also depends on the damage criterion. Available electric-field thresholds, including those of~\cite{Kos2023}, are fitted with electric-field-based models and do not independently validate this criterion. With a current-density criterion the calibrated lesion is narrower along the fibers (Section~\ref{sec:calibration}), with width-to-depth ratios below the experimental range at both voltages. With this criterion, a smaller gap-junction decrement might then be sufficient. Dedicated experiments are needed to identify the most appropriate criterion.}

Finally, it is worth positioning the proposed formulation within the broader
electroporation-modelling literature. A substantial body of work describes
electroporation from first principles at the cell scale, including classical
pore-formation and asymptotic single-cell models
\cite{Weaver1996,Neu1999,DeBruin1999,Krassowska2007}, effective-conductivity
theories for suspensions of permeabilized cells
\cite{Pavlin2003,Pavlin2005}, and mathematical cell-scale
electropermeabilization models coupling membrane dynamics to transport
\cite{Kavian2014,Leguebe2014}; more recently, these micro-scale descriptions
have been upscaled to tissue through homogenization, including a homogenized
bidomain formulation for pulsed field ablation \cite{Bihoreau2026}. These
approaches derive macroscopic tissue behaviour from membrane- and cell-level
mechanisms and are, in that sense, more physically grounded than the present
model. Our formulation instead operates directly at the tissue scale: the
orientation-dependent electroporation and gap-junction terms are
phenomenological constitutive laws whose parameters are calibrated against
experimentally observed lesion morphology rather than derived from subcellular
processes. This choice trades mechanistic derivation for a compact,
computationally efficient description that can be fitted to macroscopic lesion
data and interrogated by global sensitivity analysis; a natural direction for
future work is to connect the present phenomenological parameters to the
cell-scale and homogenized quantities established in the works above.

\section{Limitations}\label{sec:limitations}
Despite the strong agreement with experimental data, several limitations remain.
First, mechanical deformation and contact force at the electrode-tissue interface are not yet accounted for. These factors can alter local fiber orientation and tissue conductivity, thereby influencing the lesion shape and the chosen parameters. Experimental evidence indicates that contact force significantly affects lesion width and depth \cite{Verma2022}, suggesting that future work should couple electroporation modeling with mechanical deformation.

Second, the present framework is time-independent and thus protocol-specific. While suitable for static field distributions, it cannot yet capture the temporal evolution of tissue properties during pulse trains or the dynamics of gap-junction reopening between pulses. A time-resolved formulation would enable protocol-independent predictions and allow assessment of cumulative electroporation effects under varying pulse durations and frequencies. 

Parameter calibration remains partially reliant on literature values and indirect fitting due to limited direct measurements of conductivity changes during PFA. Experimental quantification of both longitudinal and transverse conductivity under strong fields would improve model accuracy. {In particular, neither the gap-junction decrement nor the lesion thresholds have been measured directly under PFA conditions, and no experimental data currently allow a choice between the electric-field and current-density criteria.} Moreover, the present calibration is performed against lesions from a single experimental setup [6]; systematic validation across multiple locations and subjects, and identification of which parameters vary within versus across subjects, remains future work.

The model is calibrated against, and reproduces, asymmetric lesion morphologies reported in the literature for \emph{acute} lesion assessment. This acute framing carries a specific caveat for pulsed field ablation. Unlike radiofrequency lesions, whose acute contraction is essentially permanent, PFA lesions have been reported to undergo a contraction that is partly reversible beyond the acute phase~\cite{Nakatani2021,Kuroki2020}. Since our calibration data are acute measurements, a component of the fiber-direction asymmetry captured here may reflect acute contraction along the fibers and could therefore diminish at chronic timescales, so the calibrated morphology should be interpreted as acute rather than as a chronic lesion prediction. More broadly, chronic post-ablation tissue behaviour also alters tissue stiffness~\cite{Castelein2026} and may further modify lesion morphology~\cite{Garrott2025}, effects that are likewise not included in the present calibration. Chronic validation, and identification of which morphological features persist, remain future work.

\section{Conclusion}
We developed a computational framework for cardiac pulsed field ablation that integrates two competing mechanisms governing tissue conductivity: orientation-dependent electroporation and voltage-induced gap-junction closure. The results show that fiber-direction conductivity changes (arising from the interplay of electroporation and gap-junction modulation) primarily determine lesion width along myocardial fibers, while transverse electroporation dominates lesion depth, width across fibers, and overall lesion volume.
When applied to realistic porcine ventricular geometries, the model reproduces experimentally observed lesion asymmetry, even with width-to-depth ratios as low as 0.9, highlighting the importance of integrating subcellular mechanisms into macroscopic PFA models in order to accurately capture the lesion morphology.

\section*{Declarations}

\begin{itemize}
\item \textbf{Ethical Approval} The animal experiments were conducted as part of the study in \cite{AmorsFigueras2023}. The animal study protocol was approved by the Animal Care and Use Committee of our institution, and adhered to the ARRIVE guidelines and the Guide for the Care and Use of Laboratory Animals. 
\item \textbf{Consent to Participate} All authors agreed to participate in this study.
\item \textbf{Consent to Publish} All authors agreed to the publication of this manuscript.
\item \textbf{Data Availability Statement} The data presented in this work are
  available from the corresponding author upon reasonable request.
\item \textbf{Authors' Individual Contributions} A.P. and L.G.G. designed the study.
A.P developed the models and wrote the original manuscript. A.P. and L.P. performed the numerical simulations, and produced plots and figures.  
G.A.F., T.G.S., A.I and J.M.G. provided the experimental data. 
D.V.M., Z.M.W. and J.M.G. provided the CT-scans that the study is based upon.
A.N. and E.V. provided the Studio software by Numericor GmbH.
All authors discussed the results and implications and commented on the manuscript. All authors agreed to the published version of the manuscript.
\item \textbf{Funding} This work has been partially supported by the State
  of Upper Austria, FFG Bridge grant PFA-Mod, Fundació La Marató de TV3
  (grant no.\ 202320-30-31) and ICREA under the ICREA Academia program.
\item \textbf{Competing interests} The authors declare that they have no
  competing interests.
\end{itemize}

\bibliography{references}

\end{document}